\documentclass{amsart}
\usepackage[utf8]{inputenc}
\usepackage{amssymb}
\usepackage{amsfonts}
\usepackage{amssymb}
\usepackage{amsmath}
\usepackage{amsthm}
\usepackage{enumitem}
\setlist[enumerate]{wide=0pt}
\setlist[enumerate,1]{label=\textup{(\arabic*)},ref=\arabic*}
\usepackage{tabularx}
\usepackage{centernot}
\usepackage{mathtools}
\usepackage{stmaryrd}
\usepackage{amsthm,amssymb}
\usepackage{etoolbox,color}
\usepackage{tikz}
\usepackage{amssymb}
\usetikzlibrary{matrix}
\usepackage{tikz-cd}
\usepackage{tikz}
\usepackage{marginnote}
\usepackage{xargs}  
\usepackage[colorlinks,citecolor=blue,urlcolor=blue, linkcolor=blue]{hyperref}
\usepackage{tikz}
\usetikzlibrary{arrows.meta, positioning}

\renewcommand{\leq}{\leqslant}

\renewcommand{\geq}{\geqslant}

\usepackage{xcolor}

\newlength{\captiongap}
\makeatletter
\def\subsection{\@startsection{subsection}{2}\z@{.5\linespacing\@plus.7\linespacing}{.3\linespacing}{\bfseries\centering}}
\makeatother

\makeatletter
\def\subsubsection{\@startsection{subsubsection}{3}\z@{.5\linespacing\@plus.7\linespacing}{.3\linespacing}{\centering}}
\makeatother

\makeatletter
\def\myfnt{\ifx\protect\@typeset@protect\expandafter\footnote\else\expandafter\@gobble\fi}
\makeatother

\newtheorem{theorem}{Theorem}[section]

\newtheorem{corollary}[theorem]{Corollary}

\newtheorem{lemma}[theorem]{Lemma}
\newtheorem{proposition}[theorem]{Proposition}

\theoremstyle{plain}

\theoremstyle{definition}

\newtheorem{fact}[theorem]{Fact}
\newtheorem{definition}[theorem]{Definition}

\newtheorem{notation}[theorem]{Notation}

\newtheorem*{nproblem}{Problem}

\theoremstyle{plain}

\newcommand{\restatedname}{}
\theoremstyle{plain}
\newtheorem*{restatedthm}{\restatedname}
\newenvironment{restate}[3][]{\renewcommand{\restatedname}{#2~\ref{#3}}\def\restatednote{#1}\ifx\restatednote\empty\begin{restatedthm}\else\begin{restatedthm}[#1]\fi}{\end{restatedthm}}

\usepackage{mathrsfs,graphicx,dsfont}
\usepackage[all]{xy}
\usepackage{microtype}
\theoremstyle{plain}

\theoremstyle{definition}

\newtheorem{context}[theorem]{Context}

\newcommand{\starprop}{\textup{(}$\star_\tau$\textup{)}}

\newcommand{\cc}{\mathfrak c}
\newcommand{\Bad}{\mathrm{Bad}}
\newcommand{\MainHaarStatement}{Let $G$ be an infinite profinite metrizable
group. Then $G$ has exactly $2^{\cc}$ subgroups $H$ with the following three
properties: $H$ has index $\cc$ in $G$, $H$ has Haar outer measure one, and
$H$ does not have the Baire property. Every subgroup of $G$ with these
properties is dense in $G$ and has Haar inner measure zero; in particular, it
is not Haar measurable.}

\title[A solution to the Haar measure problem]{A solution to the Haar measure problem}
\author{Gianluca Paolini}

\address{Department of Mathematics ``Giuseppe Peano'', University of Torino, Via Carlo Alberto 10, 10123, Italy.}
\email{gianluca.paolini@unito.it}
\thanks{The author's research was supported by the PRIN 2022 project ``Models, sets and classifications'', prot. 2022TECZJA, and by the INdAM Project 2024 (Consolidator grant) ``Groups, Crystals and Classifications''.}
\date{\today}
\makeatletter
\@namedef{subjclassname@2020}{\textup{2020} Mathematics Subject Classification}
\makeatother
\begin{document}
\begin{abstract}
We prove, in ZFC, that every infinite compact group has a subgroup which is not Haar measurable, thereby solving the Haar measure problem. By a theorem of Hern\'andez, Hofmann and Morris, it suffices to prove this for infinite metrizable profinite groups, and for these we establish considerably more: every such group has $2^{2^{\aleph_0}}$ subgroups of index $2^{\aleph_0}$ which are dense, have Haar outer measure one and Haar inner measure zero, and fail to have the Baire property.
\parfillskip=0pt
\end{abstract}
\maketitle

\section{Introduction}\label{sec:intro}

Every compact group $G$ carries a unique translation-invariant regular Borel probability measure, its \emph{Haar measure}. When $G$ is infinite, it is easy to find subsets of $G$ which are not Haar measurable: the classical construction of Vitali, applied to the cosets of a countably infinite subgroup of $G$, produces one (see \cite[Section~16.13(a)]{HR}). Whether such a set can always be chosen to be a \emph{subgroup} of $G$ is a much harder question, which has become known as the Haar measure problem.

\begin{nproblem}[Haar measure problem]
Does every infinite compact group have a subgroup which is not Haar measurable?
\end{nproblem}

The problem dates back at least to 1963, when Hewitt and Ross gave a positive answer for abelian groups \cite[Section~16.13(d)]{HR}, and it was explicitly raised by Saeki and Stromberg in 1985 \cite[p.~373]{SS}; see also \cite[Question~1]{HHM}. In the abelian case much more is known: Comfort, Raczkowski and Trigos-Arrieta proved that every infinite compact abelian group $G$ has $2^{|G|}$ dense subgroups which are not Haar measurable \cite[Theorem~3.4]{CRT}. For arbitrary compact groups, Hern\'andez, Hofmann and Morris reduced the problem to a special class of groups: if all the subgroups of an infinite compact group are Haar measurable, then the group is profinite and metrizable \cite[Theorem~2.3 and Corollary~3.3]{HHM} (for earlier partial answers in the noncommutative case we refer to the introduction of \cite{HHM}). Their approach is to look for subgroups of countable index: a subgroup of countably infinite index is never measurable, and neither is a nonclosed subgroup of finite index \cite[Proposition~1.1(a),(c)]{HHM}. As observed in \cite{BM}, this approach cannot settle the remaining case, because some infinite metrizable profinite groups have no nonclosed subgroups of countable index.

The subsequent progress used set theory. Write $\cc=2^{\aleph_0}$ for the cardinality of the continuum, and $\mathrm{non}(\mathcal N)$ for the least cardinality of a nonnull subset of the Cantor space. Brian and Mislove proved that a positive answer to the Haar measure problem is consistent with ZFC \cite[Theorem~2.5]{BM}. Their argument rests on the following observation: if $\mathrm{non}(\mathcal N)<\cc$, then an infinite metrizable profinite group $G$ has a nonnull subset of cardinality smaller than $\cc$, and the subgroup generated by this set is not measurable, because it is nonnull and has cardinality smaller than $\cc$, while every measurable set of positive measure has cardinality $\cc$. Prze\'zdziecki, Szewczak and Tsaban \cite{PST} then obtained a positive answer under a hypothesis which is a weak consequence of the Continuum Hypothesis. To an infinite metrizable profinite group $G$ they associated a cardinal invariant $\mathfrak{fm}(G)$, the \emph{Fubini--Markov number} of $G$: this is the least number of Fubini--Markov sets whose union has full measure, where the Fubini--Markov sets are certain null subsets of $G$ defined in terms of equations with coefficients in $G$. They proved that $G$ has a subgroup which is not Haar measurable whenever $\mathrm{non}(\mathcal N)\leq\mathfrak{fm}(G)$ \cite[Theorem~7]{PST}. This inequality follows from the Continuum Hypothesis, under which $\mathrm{non}(\mathcal N)\leq\cc=\aleph_1\leq\mathfrak{fm}(G)$, because the union of countably many null sets is null. They conjectured that it holds for every infinite metrizable profinite group \cite[Conjecture~9]{PST}; a proof of the conjecture would have solved the Haar measure problem. In \cite{PS}, Shelah and the author showed that this conjecture cannot be proved in ZFC: it is consistent with ZFC that there is an infinite metrizable profinite group $G_*$ such that $\mathrm{non}(\mathcal N)>\mathfrak{fm}(G_*)$ \cite[Main Theorem]{PS}. Thus the problem cannot be settled in ZFC by proving the inequality $\mathrm{non}(\mathcal N)\leq\mathfrak{fm}(G)$ for every $G$, and it remained open.

The analogous question for Baire category, in which measurable sets are replaced by sets with the Baire property, was considered by Brian and Mislove, who observed that the subgroups of countable index used in \cite{HHM} do not have the Baire property either \cite[Proposition~1.2 and Lemma~2.1]{BM}, and whose consistency result provides a subgroup which at the same time is not Haar measurable and does not have the Baire property \cite[Theorem~2.5]{BM}. Prze\'zdziecki, Szewczak and Tsaban proved the analogue of their theorem for Baire category \cite[Theorem~8]{PST}, and Po\'or proved in ZFC that every nondiscrete locally compact group has a subgroup which is null and nonmeager \cite{Poor}; by Pettis's theorem \cite[Theorem~9.9]{Kechris} such a subgroup does not have the Baire property. 

In this paper we solve the Haar measure problem in ZFC, and in doing so we prove more than the problem asks for. Indeed, by the theorem of Hern\'andez, Hofmann and Morris recalled above, it would suffice to find one subgroup which is not Haar measurable in every infinite profinite metrizable group, whereas for these groups we prove the following stronger statement, which deals with measure and Baire category at the same time. The notions which occur in it are recalled in Section~\ref{sec:pre}.

\begin{theorem}\label{thm:all}
\MainHaarStatement
\end{theorem}

The number $2^{\cc}$ in Theorem~\ref{thm:all} is the largest possible, since an infinite profinite metrizable group has cardinality $\cc$ and hence has only $2^{\cc}$ subsets. Together with the results of Hern\'andez, Hofmann and Morris, Theorem~\ref{thm:all} gives a positive solution of the Haar measure problem, in which the subgroup can moreover be chosen without the Baire property.

\begin{corollary}[Solution of the Haar measure problem]\label{cor:haar}
Every infinite compact group has a subgroup which is not Haar measurable and does not have the Baire property.
\end{corollary}

\begin{proof}
Let $G$ be an infinite compact group. If $G$ is profinite and metrizable, then the claim holds by Theorem~\ref{thm:all}. If $G$ is not profinite, then $G$ has a subgroup of countably infinite index \cite[Theorem~2.3]{HHM}. If $G$ is profinite and not metrizable, then $G$ has no countable base, and so it has a subgroup of finite index which is not closed \cite[Corollary~3.3]{HHM}. In both cases the subgroup is not Haar measurable \cite[Proposition~1.1(a),(c)]{HHM} and does not have the Baire property \cite[Proposition~1.2]{BM}; see also \cite[Lemma~2.1]{BM}.
\end{proof}

The proof of Theorem~\ref{thm:all} uses the axiom of choice, through a recursion along a well-ordering of length $\cc$, and some use of the axiom of choice cannot be avoided: if the existence of an inaccessible cardinal is consistent with ZFC, then Theorem~\ref{thm:all} and Corollary~\ref{cor:haar} cannot be proved in ZF + DC (Zermelo--Fraenkel set theory without the axiom of choice, together with the principle of dependent choices). Indeed, in the model of ZF + DC constructed by Solovay \cite{Solovay} all the subsets of every compact metrizable group, for instance of $(\mathbb Z/2\mathbb Z)^\omega$, are Haar measurable and have the Baire property; see \cite[p.~55]{Solovay}, where this is stated for complete separable metric spaces.

The proof of Theorem~\ref{thm:all} follows the general strategy of the proof of \cite[Theorem~7]{PST}: a recursion of length $\cc$ in which the generators of the required subgroup are chosen one at a time. In \cite{PST} this strategy is carried out under a set-theoretic hypothesis which cannot be proved in ZFC \cite{PS}. What makes it work here, with no hypothesis beyond ZFC, is the following idea. We construct a Cantor set $P\subseteq G$ such that, on every left translate of $P$, each single requirement on the next generator rules out only finitely many points. A suitable translate of $P$ meets the set in which the next generator has to be chosen in $\cc$ points. Hence the next generator can be chosen even after fewer than $\cc$ requirements have been imposed on it. The preliminaries are in Section~\ref{sec:pre}; the proof is outlined in Section~\ref{sec:outline}, and it is carried out in Section~\ref{sec:proof}.

\medskip\noindent
\textbf{AI Disclosure.} The proof of Theorem~\ref{thm:all} was obtained by the author with help from AI systems. The main contribution of AI is in the probabilistic part of the proof: in conversations with GPT-6.2 Astra (OpenAI), the model proposed the thresholds of Section~\ref{subsec:equations} and the counting argument of Section~\ref{subsec:finite}, which lead to Lemmas~\ref{lem:bad-small} and~\ref{lem:null}. Claude Fable 5.2 (Anthropic) was used to reorganise the exposition, to check the proofs and simplify certain passages, and to find and check references. The author has checked every argument and every reference, and takes full responsibility for the content of the paper.

\section{Preliminaries}\label{sec:pre}

\begin{context}\label{ctx:global}
Throughout the paper, $\omega$ is the first infinite ordinal, which we identify with the set of natural numbers, and $\cc=2^{\aleph_0}$. For integers $k\leq m$ we write $[k,m]=\{k,k+1,\ldots,m\}$, except that $[0,1]$ is always the real unit interval. For sets $S$ and $Z$, we write $Z^S$ for the set of all functions from $S$ to $Z$, and we write its elements as tuples $\bar z=(z_i)_{i\in S}$. Given a group $H$, we denote by $e_H$, or simply by $e$, its identity element, and by $\langle A\rangle$ the subgroup of $H$ generated by a subset $A$ of $H$; the \emph{index} of a subgroup of $H$ is the cardinality of the set of its left cosets. All topological groups are assumed to be Hausdorff, finite groups carry the discrete topology, and products of topological spaces carry the product topology. In a compact Hausdorff space the closed subsets are exactly the compact subsets. The \emph{Borel sets} of a topological space are the members of the smallest $\sigma$-algebra which contains its open subsets, a \emph{$G_\delta$ set} is the intersection of countably many open subsets, and a \emph{Cantor set} is a subspace which is homeomorphic to the Cantor space $2^\omega=\{0,1\}^\omega$. For Baire category (meager sets and sets with the Baire property) we use the terminology of \cite[Section~8]{Kechris}.
\end{context}

\subsection{Haar measure and Baire category}\label{subsec:haar}

Let $G$ be a compact group. The \emph{Haar measure} of $G$ \cite[Section~15]{HR} is the unique Borel probability measure $\mu_G$ on $G$ which is invariant under left translations, that is, $\mu_G(gB)=\mu_G(B)$ for every $g\in G$ and every Borel set $B\subseteq G$, and which is regular, that is, such that the measure of every Borel set $B$ is the supremum of the measures of the closed subsets of $B$ and the infimum of the measures of the open sets which contain $B$.

\begin{lemma}\label{lem:haar-basic}
Let $G$ be a compact group.
\begin{enumerate}
\item\label{haar:open} Every nonempty open subset of $G$ has positive Haar measure.
\item\label{haar:points} If $G$ is infinite, then every countable subset of $G$ has Haar measure zero.
\item\label{haar:finite} Let $\pi:G\to K$ be a continuous surjective homomorphism onto a finite group $K$. Then for every $B\subseteq K$ the set $\pi^{-1}(B)$ is open and closed in $G$, and $\mu_G(\pi^{-1}(B))$ is the proportion $|B|/|K|$ of $B$ in $K$.
\end{enumerate}
\end{lemma}

\begin{proof}
All three statements follow at once from the invariance of $\mu_G$ under left translations: finitely many left translates of a nonempty open set cover $G$; the singletons all have the same measure, which is zero if $G$ is infinite; and the sets $\pi^{-1}(\{y\})$, for $y\in K$, are the $|K|$ left cosets of the kernel of $\pi$, which are pairwise disjoint, of the same measure, and open, because $K$ is discrete. See also \cite[(15.8)(i) and (15.17)(b)]{HR} and \cite[Lemma~2.1]{CRT}.
\end{proof}

\begin{definition}\label{def:outer}
Let $G$ be a compact group and $E\subseteq G$. The \emph{Haar outer measure} and the \emph{Haar inner measure} of $E$ are, respectively, $\mu_G^{+}(E)=\inf\{\mu_G(B):E\subseteq B,\ B\text{ Borel}\}$ and $\mu_G^{-}(E)=\sup\{\mu_G(B):B\subseteq E,\ B\text{ Borel}\}$. The set $E$ is \emph{Haar measurable} if $\mu_G^{-}(E)=\mu_G^{+}(E)$, that is, if $E$ is measurable with respect to the completion of the measure $\mu_G$.
\end{definition}

Clearly $\mu_G^{-}(E)\leq\mu_G^{+}(E)$, and both $\mu_G^{-}$ and $\mu_G^{+}$ are monotone and invariant under left translations; moreover, $\mu_G^{+}(E)=1-\mu_G^{-}(G\setminus E)$ for every $E\subseteq G$, because a set $B$ is a Borel set which contains $E$ if and only if $G\setminus B$ is a Borel set which is contained in $G\setminus E$.

\begin{lemma}\label{lem:outer-one}
Let $G$ be a compact group and $E\subseteq G$. Then $\mu_G^{+}(E)=1$ if and only if $E$ meets every compact set $C\subseteq G$ such that $\mu_G(C)>0$.
\end{lemma}

\begin{proof}
We have $\mu_G^{+}(E)=1$ if and only if $\mu_G^{-}(G\setminus E)=0$, that is, if and only if every Borel set which is contained in $G\setminus E$ has measure zero. Since $\mu_G$ is regular, this holds if and only if every compact set which is contained in $G\setminus E$ has measure zero, that is, if and only if $E$ meets every compact set of positive measure.
\end{proof}

\begin{lemma}\label{lem:proper}
Let $G$ be a compact group and $H$ a subgroup of $G$ such that $H\ne G$ and $\mu_G^{+}(H)=1$. Then $H$ is dense in $G$ and $\mu_G^{-}(H)=0$; in particular, $H$ is not Haar measurable.
\end{lemma}

\begin{proof}
The closure of $H$ is a Borel set which contains $H$, so it has measure one. Its complement is an open set of measure zero, and hence it is empty, by Lemma~\ref{lem:haar-basic}(\ref{haar:open}). Thus $H$ is dense in $G$. Now choose $g\in G\setminus H$. Then $H\subseteq G\setminus gH$ and $\mu_G^{+}(gH)=\mu_G^{+}(H)=1$, and hence $\mu_G^{-}(H)\leq\mu_G^{-}(G\setminus gH)=1-\mu_G^{+}(gH)=0$ (see also \cite[Theorem~1.4(c)]{CRT}).
\end{proof}

\begin{lemma}\label{lem:nonmeager}
Let $Z$ be a compact Hausdorff space and $A\subseteq Z$. If $A$ meets every dense $G_\delta$ subset of $Z$, then $A$ is nonmeager.
\end{lemma}

\begin{proof}
Suppose that $A$ is meager, say $A\subseteq\bigcup_{n<\omega}F_n$ with each $F_n$ closed and nowhere dense. Then $D=\bigcap_{n<\omega}(Z\setminus F_n)$ is a $G_\delta$ set, which is dense by the Baire Category Theorem \cite[Theorem~8.4]{Kechris}, and $A\cap D=\varnothing$.
\end{proof}

\begin{lemma}\label{lem:no-BP}
Let $G$ be a compact group and $H$ a dense subgroup of $G$ with $H\ne G$. If $H$ is nonmeager, then $H$ does not have the Baire property.
\end{lemma}

\begin{proof}
By Pettis's theorem, a nonmeager subgroup of $G$ with the Baire property is open, and hence closed, in $G$ \cite[Theorem~9.9 and Exercise~9.11]{Kechris}; and a closed dense subgroup of $G$ is equal to $G$.
\end{proof}

\subsection{Compact metrizable groups and Cantor sets}\label{subsec:metrizable}

Recall that every compact metrizable space is a Polish space, that is, a separable space whose topology is induced by a complete metric. We need the perfect set theorem for Borel sets.

\begin{fact}[{\cite[Corollary~6.5 and Theorem~13.6]{Kechris}}]\label{fact:perfect}
Let $Z$ be a Polish space and $Y\subseteq Z$ an uncountable Borel set. Then $Y$ contains a Cantor set, and $|Y|=\cc$.
\end{fact}

\begin{lemma}\label{lem:metrizable}
Let $G$ be an infinite compact metrizable group. Then $|G|=\cc$, and $G$ has at most $\cc$ closed subsets and at most $\cc$ $G_\delta$ subsets.
\end{lemma}

\begin{proof}
The set $G$ is uncountable by Lemma~\ref{lem:haar-basic}(\ref{haar:points}), so $|G|=\cc$ by Fact~\ref{fact:perfect}. A compact metrizable space has a countable base; so it has at most $2^{\aleph_0}=\cc$ open subsets, hence at most $\cc$ closed subsets, and at most $\cc^{\aleph_0}=\cc$ $G_\delta$ subsets.
\end{proof}

The following lemma on the translates of a Cantor set is applied in Section~\ref{subsec:select}. For the sets of positive Haar measure it is a special case of \cite[Lemma~3.2]{EV}. For the dense $G_\delta$ sets it is proved in \cite[Lemma~13]{DRVV} when the group is abelian; since our groups need not be abelian, we include a short direct proof of this case.

\begin{lemma}\label{lem:translates}
Let $G$ be a compact metrizable group, $Q\subseteq G$ a Cantor set, and $C\subseteq G$ a compact set of positive Haar measure or a dense $G_\delta$ set. Then there is $t\in G$ such that $|C\cap tQ|=\cc$, where $tQ=\{tq:q\in Q\}$.
\end{lemma}

\begin{proof}
If $C$ is compact and $\mu_G(C)>0$, then the conclusion holds by \cite[Lemma~3.2]{EV}, applied to the locally compact Polish group $G$, to the perfect set $Q$ and to the Borel set $C$. Suppose now that $C$ is a dense $G_\delta$ subset of $G$, and choose a countable dense subset $D$ of $Q$. For every $d\in D$, the set $Cd^{-1}=\{cd^{-1}:c\in C\}$ is a dense $G_\delta$ subset of $G$, and so by the Baire Category Theorem \cite[Theorem~8.4]{Kechris} there is $t\in\bigcap_{d\in D}Cd^{-1}$. Then $tD\subseteq C\cap tQ$, and since $tD$ is dense in $tQ$, the set $C\cap tQ$ is a dense $G_\delta$ subset of the Cantor set $tQ$. Such a set is uncountable. Indeed, write $C\cap tQ=\bigcap_{i<\omega}W_i$, where each $W_i$ is open and dense in $tQ$. If $C\cap tQ$ were countable, then $tQ$, which has no isolated points, would be the union of the countably many closed nowhere dense sets $tQ\setminus W_i$, for $i<\omega$, and $\{y\}$, for $y\in C\cap tQ$, contradicting the Baire Category Theorem. Hence $|C\cap tQ|=\cc$ by Fact~\ref{fact:perfect}.
\end{proof}

\subsection{Profinite groups}\label{subsec:profinite}

A \emph{profinite group} is a compact group which is totally disconnected. We use profiniteness only through the following lemma, which provides continuous finite quotients of arbitrarily large order; these quotients need not be compatible with each other.

\begin{lemma}\label{lem:finite-quotients}
Let $G$ be an infinite profinite group. Then for every $n<\omega$ there is a continuous surjective homomorphism $\pi_n:G\to K_n$ onto a finite group $K_n$ of order at least $2^{n+1}$.
\end{lemma}

\begin{proof}
Let $n<\omega$ and $r=2^{n+1}$, and choose pairwise distinct elements $g_1,\ldots,g_r$ of $G$. Since every neighborhood of the identity of a profinite group contains an open normal subgroup \cite[Theorem~2.1.3]{RZ}, there is an open normal subgroup $D$ of $G$ which contains none of the elements $g_i^{-1}g_j$, for distinct $i,j\in[1,r]$. The cosets of $D$ are open and pairwise disjoint, and they cover the compact space $G$; so $K_n=G/D$ is finite, and the quotient homomorphism $\pi_n:G\to K_n$ is continuous. Since $\pi_n(g_i)\ne\pi_n(g_j)$ for distinct $i,j\in[1,r]$, we have $|K_n|\geq r=2^{n+1}$.
\end{proof}

\subsection{Words, equations and irredundant sets}\label{subsec:words}

\begin{notation}\label{not:words}
Let $H$ be a group and $0\leq k<\omega$. We write $H^k$ for the set of the $k$-tuples $\bar h=(h_1,\ldots,h_k)$ of elements of $H$; thus $H^0$ has exactly one element, the empty tuple, which we denote by $\varnothing$. A \emph{word} in the variables $x_1,\ldots,x_k$ is a finite sequence $w$, possibly empty, of symbols from the list $x_1,x_1^{-1},\ldots,x_k,x_k^{-1}$. We write $w=w(x_1,\ldots,x_k)$ to indicate the variables; not all of them need occur in $w$, and the number $k$ is part of the datum. For $\bar h\in H^k$, we denote by $w(\bar h)=w(h_1,\ldots,h_k)$ the element of $H$ which is obtained by replacing in $w$ every symbol $x_i$ by $h_i$ and every symbol $x_i^{-1}$ by $h_i^{-1}$, and by multiplying in $H$ the resulting elements in the order in which they occur; for the empty word this is the identity $e_H$ of $H$. Every homomorphism $\pi:H\to H'$ of groups satisfies $\pi(w(h_1,\ldots,h_k))=w(\pi(h_1),\ldots,\pi(h_k))$. For every $0\leq k<\omega$ there are at most countably many words in the variables $x_1,\ldots,x_k$.
\end{notation}

\begin{definition}\label{def:irredundant}
A subset $A$ of a group $H$ is \emph{irredundant} if $a\notin\langle A\setminus\{a\}\rangle$ for every $a\in A$.
\end{definition}

The subgroup generated by a subset $B$ of a group $H$ is the set of the elements $w(b_1,\ldots,b_k)$, for $0\leq k<\omega$, $w$ a word in the variables $x_1,\ldots,x_k$ and pairwise distinct $b_1,\ldots,b_k\in B$; here each element of $B$ which occurs in a product is listed only once, and the same variable is used at all its occurrences. Hence we have the following reformulation of irredundance.

\begin{lemma}\label{lem:irredundant-words}
A subset $A$ of a group $H$ is irredundant if and only if, for every $1\leq k<\omega$, every word $w(x_1,\ldots,x_{k-1})$ and all pairwise distinct $a_1,\ldots,a_k\in A$, we have $w(a_1,\ldots,a_{k-1})\ne a_k$.
\end{lemma}

\begin{definition}\label{def:equations}
An \emph{equation} is an expression of the form $w(x_1,\ldots,x_{k-1})=x_k$, where $1\leq k<\omega$ and $w=w(x_1,\ldots,x_{k-1})$ is a word (Notation~\ref{not:words}); its \emph{unknowns} are the $k$ distinct variables $x_1,\ldots,x_k$; in particular, the unknown $x_k$ does not occur in $w$. We write $\mathfrak{e}\doteq w(x_1,\ldots,x_{k-1})=x_k$ to say that $\mathfrak{e}$ is this equation; in this case we write $w_{\mathfrak{e}}$ for the word $w$, and we write $\mathfrak{e}=\mathfrak{e}(k)$ to indicate that $\mathfrak{e}$ has the $k$ unknowns $x_1,\ldots,x_k$. Let $\mathfrak{e}\doteq w(x_1,\ldots,x_{k-1})=x_k$ be an equation and $H$ a group.
\begin{enumerate}
\item\label{eq:solution} A \emph{solution of $\mathfrak{e}$ in $H$} is a tuple $\bar h\in H^k$ such that $w(h_1,\ldots,h_{k-1})=h_k$.
\item\label{eq:tuple} For $I\subseteq[1,k]$, a tuple $\bar a=(a_i)_{i\in I}\in H^I$ (Context~\ref{ctx:global}) gives the value $a_i$ to the unknown $x_i$, for every $i\in I$, and no value to the other unknowns. The elements $a_i$ are the \emph{coordinates} of $\bar a$, and $|I|$ is its \emph{length}; a tuple of length $s$ is also called an \emph{$s$-tuple}. For $I=\varnothing$ the only tuple is the empty tuple $\varnothing$, and for $I=[1,k]$ the tuples in $H^I$ are the tuples $(a_1,\ldots,a_k)\in H^k$.
\item\label{eq:extend} If $\bar a\in H^I$, $i\in[1,k]\setminus I$ and $c\in H$, then $\bar a[x_i\mapsto c]\in H^{I\cup\{i\}}$ is the tuple which gives the value $c$ to the unknown $x_i$ and the value $a_j$ to the unknown $x_j$, for every $j\in I$.
\item\label{eq:completion} The \emph{completions} of a tuple $\bar a\in H^I$ are the tuples $\bar h\in H^k$ such that $h_i=a_i$ for every $i\in I$; thus a completion of $\bar a$ gives a value to all the unknowns of $\mathfrak{e}$.
\end{enumerate}
\end{definition}

With this terminology, Lemma~\ref{lem:irredundant-words} says that a subset $A$ of a group $H$ is irredundant if and only if, for every equation $\mathfrak{e}=\mathfrak{e}(k)$, no tuple in $H^k$ whose coordinates are pairwise distinct elements of $A$ is a solution of $\mathfrak{e}$ in $H$. The case $k=1$ is included: the only equation with one unknown says that $x_1$ is the identity.

The following lemma lists the properties of the subgroups generated by the subsets of an irredundant set $A$ which is divided into three parts $A_0$, $A_1$ and $A_2$. The set $A_0$ is responsible for their Haar outer measure and for the fact that they are nonmeager, the set $A_1$ for their index, and the set $A_2$ for their number.

\begin{lemma}\label{lem:split}
Let $G$ be an infinite compact metrizable group and $A\subseteq G$ an irredundant set which is the union of three pairwise disjoint sets $A_0$, $A_1$ and $A_2$, where $|A_1|=|A_2|=\cc$. For $Y\subseteq A_2$ let $H_Y=\langle A_0\cup Y\rangle$.
\begin{enumerate}
\item\label{split:distinct} If $Y,Y'\subseteq A_2$ and $Y\ne Y'$, then $H_Y\ne H_{Y'}$. Thus there are $2^{\cc}$ subgroups of the form $H_Y$.
\item\label{split:index} For every $Y\subseteq A_2$, the subgroup $H_Y$ has index $\cc$ in $G$; in particular, $H_Y\ne G$.
\item\label{split:measure} If $A_0$ meets every compact subset of $G$ of positive Haar measure, then, for every $Y\subseteq A_2$, we have $\mu_G^{+}(H_Y)=1$ and $\mu_G^{-}(H_Y)=0$, and the subgroup $H_Y$ is dense in $G$ and is not Haar measurable.
\item\label{split:category} If $A_0$ meets every dense $G_\delta$ subset of $G$, then $H_Y$ is nonmeager in $G$ for every $Y\subseteq A_2$.
\end{enumerate}
\end{lemma}

\begin{proof}
(1) We show that $H_Y\cap A_2=Y$, so that $Y$ can be recovered from $H_Y$. Clearly $Y\subseteq H_Y\cap A_2$. If $a\in A_2\setminus Y$, then $A_0\cup Y\subseteq A\setminus\{a\}$, so $H_Y\subseteq\langle A\setminus\{a\}\rangle$, and $a\notin H_Y$ because $A$ is irredundant.

\smallskip\noindent
(2) Let $b,b'\in A_1$ be distinct. If $bH_Y=b'H_Y$, then $b\in b'H_Y\subseteq\langle A_0\cup Y\cup\{b'\}\rangle\subseteq\langle A\setminus\{b\}\rangle$, contradicting the irredundance of $A$. Hence the left cosets $bH_Y$, $b\in A_1$, are pairwise distinct, and the index of $H_Y$ is at least $|A_1|=\cc$. It is at most $|G|=\cc$ (Lemma~\ref{lem:metrizable}).

\smallskip\noindent
(3) Since $A_0\subseteq H_Y$, the subgroup $H_Y$ meets every compact subset of $G$ of positive Haar measure, and so $\mu_G^{+}(H_Y)=1$ by Lemma~\ref{lem:outer-one}. Moreover $H_Y\ne G$ by (2). Hence $H_Y$ is dense in $G$, $\mu_G^{-}(H_Y)=0$ and $H_Y$ is not Haar measurable, by Lemma~\ref{lem:proper}.

\smallskip\noindent
(4) Since $A_0\subseteq H_Y$, the subgroup $H_Y$ meets every dense $G_\delta$ subset of $G$, and so it is nonmeager by Lemma~\ref{lem:nonmeager}.
\end{proof}

\subsection{Mycielski's theorem}\label{subsec:tools}

\begin{notation}\label{not:product}
Let $G$ be a compact metrizable group and $1\leq r<\omega$. We write $\mu_G^r$ for the product measure on $G^r$ of $r$ copies of $\mu_G$, that is, for the unique Borel probability measure on $G^r$ such that $\mu_G^r(B_1\times\cdots\times B_r)=\mu_G(B_1)\cdots\mu_G(B_r)$ for all Borel sets $B_1,\ldots,B_r\subseteq G$. Similarly, we write $\lambda$ for the Lebesgue measure on the interval $[0,1]$, restricted to the Borel sets, and $\lambda^r$ for the product measure on $[0,1]^r$ of $r$ copies of $\lambda$.
\end{notation}

The following theorem of Mycielski is the measure-theoretic counterpart of a well-known theorem of Mycielski and Kuratowski on Baire category \cite[Theorem~19.1]{Kechris}. We quote it in the formulation of \cite[Theorem~2.13]{HJS}.

\begin{fact}[{\cite[Theorem~1]{Mycielski}, \cite[Theorem~2.13]{HJS}}]\label{fact:mycielski}
For every $i<\omega$ let $1\leq r_i<\omega$ and let $R_i\subseteq[0,1]^{r_i}$ be a Borel set such that $\lambda^{r_i}(R_i)=1$. Then there is a Cantor set $C\subseteq[0,1]$ such that $(x_1,\ldots,x_{r_i})\in R_i$ for every $i<\omega$ and all pairwise distinct $x_1,\ldots,x_{r_i}\in C$.
\end{fact}

We need this theorem for the Haar measure of a compact metrizable group in place of the Lebesgue measure. It can be transferred by means of the isomorphism theorem for measures \cite[Theorem~17.41]{Kechris}. Recall that a \emph{Borel isomorphism} between two topological spaces $Z$ and $Z'$ is a bijection $h:Z\to Z'$ such that, for every $B\subseteq Z$, the set $B$ is a Borel subset of $Z$ if and only if $h(B)$ is a Borel subset of $Z'$.

\begin{lemma}\label{lem:mycielski}
Let $G$ be an infinite compact metrizable group and, for every $i<\omega$, let $1\leq r_i<\omega$ and let $N_i\subseteq G^{r_i}$ be a Borel set such that $\mu_G^{r_i}(N_i)=0$. Then there is a Cantor set $P\subseteq G$ such that $(p_1,\ldots,p_{r_i})\notin N_i$ for every $i<\omega$ and all pairwise distinct $p_1,\ldots,p_{r_i}\in P$.
\end{lemma}

\begin{proof}
The measure $\mu_G$ is a Borel probability measure on the compact metrizable space $G$, and every point of $G$ has measure zero (Lemma~\ref{lem:haar-basic}(\ref{haar:points})). Hence, by the isomorphism theorem for measures \cite[Theorem~17.41]{Kechris}, there is a Borel isomorphism $h:G\to[0,1]$ such that $\lambda(h(B))=\mu_G(B)$ for every Borel set $B\subseteq G$. For $1\leq r<\omega$ let $h^r:G^r\to[0,1]^r$ be the bijection which sends $(g_1,\ldots,g_r)$ to $(h(g_1),\ldots,h(g_r))$. Since $G$ and $[0,1]$ have countable bases, the Borel sets of $G^r$ and those of $[0,1]^r$ form the $\sigma$-algebras generated by the products of $r$ Borel sets, and $h^r$ maps the products of $r$ Borel subsets of $G$ onto the products of $r$ Borel subsets of $[0,1]$. Hence $h^r$ is a Borel isomorphism from $G^r$ onto $[0,1]^r$. Moreover, the Borel probability measure $B\mapsto\lambda^r(h^r(B))$ on $G^r$ agrees with $\mu_G^r$ on the products of $r$ Borel sets, and so $\lambda^r(h^r(B))=\mu_G^r(B)$ for every Borel set $B\subseteq G^r$, by the uniqueness of the product measure (Notation~\ref{not:product}). For $i<\omega$ let $R_i=[0,1]^{r_i}\setminus h^{r_i}(N_i)$; thus $R_i$ is a Borel set and $\lambda^{r_i}(R_i)=1$. By Fact~\ref{fact:mycielski} there is a Cantor set $C\subseteq[0,1]$ such that $(x_1,\ldots,x_{r_i})\in R_i$ for every $i<\omega$ and all pairwise distinct $x_1,\ldots,x_{r_i}\in C$. The map $h$ need not be a homeomorphism, so $h^{-1}(C)$ need not be a Cantor set; but it is an uncountable Borel subset of $G$, and so it contains a Cantor set $P$ (Fact~\ref{fact:perfect}).
If $i<\omega$ and $p_1,\ldots,p_{r_i}$ are pairwise distinct points of $P$, then $h(p_1),\ldots,h(p_{r_i})$ are pairwise distinct points of $C$, so that $h^{r_i}(p_1,\ldots,p_{r_i})\in R_i$, that is, $(p_1,\ldots,p_{r_i})\notin N_i$.
\end{proof}

\section{Outline of the proof}\label{sec:outline}

Let $G$ be an infinite profinite metrizable group. By Lemma~\ref{lem:split}, in order to prove Theorem~\ref{thm:all} it suffices to find a suitable irredundant subset of $G$. Thus the core of the paper is the following statement, which is Proposition~\ref{prop:select} below: \emph{if $(C_\alpha)_{\alpha<\cc}$ is a sequence of subsets of $G$, each of which is a compact set of positive Haar measure or a dense $G_\delta$ set, then there are pairwise distinct points $c^*_\alpha\in C_\alpha$ such that the set $\{c^*_\alpha:\alpha<\cc\}$ is irredundant}.

The points $c^*_\alpha$ are chosen one at a time, by recursion on $\alpha<\cc$; this is also the plan of the proof of \cite[Theorem~7]{PST}. The set of the points chosen so far has to be irredundant, that is, for every equation $\mathfrak{e}=\mathfrak{e}(k)$, no tuple in $G^k$ whose coordinates are pairwise distinct points chosen so far may be a solution of $\mathfrak{e}$ in $G$ (Lemma~\ref{lem:irredundant-words}). This condition alone, however, is too weak to be preserved along the recursion: it does not prevent the sets which the next point has to avoid from being large. For example, consider the equation $\mathfrak{e}\doteq x_2x_1x_2^{-1}=x_3$, and suppose that two of the points chosen before stage $\alpha$, say $c^*_\beta$ and $c^*_\gamma$, are conjugate in $G$, say $c^*_\beta=d\,c^*_\gamma d^{-1}$ with $d\in G$. Then the new point $c^*_\alpha$ has to be chosen outside the set $\{u\in G:u\,c^*_\gamma u^{-1}=c^*_\beta\}=dD$, where $D$ is the centralizer of $c^*_\gamma$ in $G$. If $D$ is open, then $dD$ is a compact set of positive Haar measure, and it may happen that $C_\alpha\subseteq dD$; then $c^*_\alpha$ cannot be chosen. This situation does occur: in the group $S_3\times(\mathbb Z/2\mathbb Z)^\omega$ take $c^*_\gamma=(\sigma,0)$ and $c^*_\beta=(\sigma',0)$, where $\sigma$ and $\sigma'$ are two distinct transpositions of the symmetric group $S_3$; the set $\{c^*_\beta,c^*_\gamma\}$ is irredundant, and $dD$ is an open coset of Haar measure $1/3$. (In the recursive case of the proof of \cite[Theorem~7]{PST}, where $\mathrm{non}(\mathcal N)=\cc$, the next generator has to avoid fewer than $\cc$ Fubini--Markov sets, and the hypothesis $\mathrm{non}(\mathcal N)\leq\mathfrak{fm}(G)$ ensures that their union does not have full measure.)

The remedy is to prevent this situation in advance, by a condition on the points chosen so far which concerns also the tuples in which only some of the unknowns of an equation have a value, and which is quantitative. We fix continuous surjective homomorphisms $\pi_n:G\to K_n$ onto finite groups, for $n<\omega$, such that $|K_n|\geq2^{n+1}$ (Lemma~\ref{lem:finite-quotients}). Let $\mathfrak{e}=\mathfrak{e}(k)$ be an equation, $I\subseteq[1,k]$, $s=|I|$ and $\bar g\in G^I$. For $n<\omega$, we compare the proportion of the solutions of $\mathfrak{e}$ in $K_n$ among the completions of the tuple $\pi_n(\bar g)=(\pi_n(g_i))_{i\in I}$ with the \emph{threshold} $\beta^{(k)}_{n,s}=|K_n|^{-(k+1-s)/(k+1)}$: we say that $\bar g$ is \emph{below its threshold at level $n$} if this proportion is at most $\beta^{(k)}_{n,s}$, and that $\bar g$ is \emph{admissible for $\mathfrak{e}$} if it is below its threshold at infinitely many levels (Definition~\ref{def:admissible}). The thresholds increase with the length $s$ of the tuple, from $1/|K_n|$ for $s=0$ to $|K_n|^{-1/(k+1)}<1$ for $s=k$. The first one is the proportion of the solutions of $\mathfrak{e}$ among all the tuples in $K_n^k$; so the empty tuple is admissible, and this is where the recursion starts. The last one is smaller than $1$; so an admissible tuple in which all the unknowns have a value is not a solution of $\mathfrak{e}$ in $G$, and this is what we want at the end (Lemma~\ref{lem:adm-easy}). For the lengths in between, admissibility excludes the situation described above: if the tuple which gives the value $c^*_\gamma$ to $x_1$ and the value $c^*_\beta$ to $x_3$ is admissible for the equation $x_2x_1x_2^{-1}=x_3$, then $\mu_G(dD)\leq\beta^{(3)}_{n,2}=|K_n|^{-1/2}$ for infinitely many $n$, because $\pi_n$ maps $dD$ into the set of the elements of $K_n$ which conjugate $\pi_n(c^*_\gamma)$ to $\pi_n(c^*_\beta)$ (Lemma~\ref{lem:haar-basic}(\ref{haar:finite})); hence $\mu_G(dD)=0$.

Measure zero, however, is not enough for the recursion: a null set can have cardinality $\cc$, and at a given stage the new point has to avoid fewer than $\cc$ sets of this kind, which may well cover $C_\alpha$. The key lemma of the paper (Lemma~\ref{lem:extension}) provides a Cantor set $P\subseteq G$ with the following property: \emph{if a tuple $\bar g$ is admissible for an equation $\mathfrak{e}=\mathfrak{e}(k)$, $x_i$ is an unknown of $\mathfrak{e}$ which has no value in $\bar g$, and $t\in G$, then for all the points $u$ of the translate $tP$ of $P$, with fewer than $m_k=k(k+1)+1$ exceptions, the tuple $\bar g[x_i\mapsto u]$, which extends $\bar g$ by giving the value $u$ to the unknown $x_i$, is admissible for $\mathfrak{e}$}. Granted this lemma, the recursion is easy (Section~\ref{subsec:select}). We maintain the condition that all the tuples of pairwise distinct points chosen so far are admissible, for all the equations. At stage $\alpha$ this amounts to fewer than $\cc$ requirements on the new point, each of which excludes only finitely many points of a translate $tP$ of $P$; and by Lemma~\ref{lem:translates} the set $C_\alpha$ meets some translate $tP$ of $P$ in $\cc$ points.

The Cantor set $P$ is obtained as follows. Fix an equation $\mathfrak{e}=\mathfrak{e}(k)$, a set $I\subseteq[1,k]$ and $i\in[1,k]\setminus I$; we call the triple $\tau=(\mathfrak{e},I,i)$ a \emph{test}. Let $t\in G$, and let $\bar g\in G^I$ be below its threshold at level $n$. Since $\pi_n$ is a homomorphism, whether the tuple $\bar g[x_i\mapsto tz]$ is above its threshold at level $n$ depends only on $\pi_n(z)$: this happens if and only if $\pi_n(z)$ belongs to a certain subset of $K_n$, a \emph{bad set} of $\tau$ at level $n$. By Markov's inequality, a bad set contains at most a proportion $\varepsilon^{(k)}_n=|K_n|^{-1/(k+1)}$ of the elements of $K_n$ (Lemma~\ref{lem:bad-small}). The bad set depends on the pair $(\bar g,t)$ only through its image $(\pi_n(\bar g),\pi_n(t))$ in the finite group $K_n$; so, although there are uncountably many pairs $(\bar g,t)$, there are at most $|K_n|^k$ bad sets of $\tau$ at level $n$. We say that an $m_k$-tuple $(z_1,\ldots,z_{m_k})$ of points of $G$ is \emph{$\tau$-trapped at level $n$} if some bad set of $\tau$ at level $n$ contains all the elements $\pi_n(z_1),\ldots,\pi_n(z_{m_k})$. If the points $z_1,\ldots,z_{m_k}$ are chosen at random and independently, each of them according to the Haar measure of $G$, then this happens with probability at most $|K_n|^k\,(\varepsilon^{(k)}_n)^{m_k}=|K_n|^{-1/(k+1)}\leq2^{-(n+1)/(k+1)}$: all the $m_k$ elements must fall into one and the same bad set, so that the number of the bad sets enters the estimate only once, and the exponent $m_k$ is what compensates for it. Since these bounds form a convergent series, by the first Borel--Cantelli lemma almost every $m_k$-tuple in $G^{m_k}$ is $\tau$-trapped only at finitely many levels (Lemma~\ref{lem:null}). There are countably many tests, and a theorem of Mycielski (Fact~\ref{fact:mycielski}) turns ``almost every $m_k$-tuple'' into ``every $m_k$-tuple of pairwise distinct points of a suitable Cantor set $P$'' (Lemma~\ref{lem:cantor}). Now let $\bar g\in G^I$ be admissible for $\mathfrak{e}$, and let $tp_1,\ldots,tp_{m_k}$ be pairwise distinct points of $tP$. At infinitely many levels the tuple $\bar g$ is below its threshold and the $m_k$-tuple $(p_1,\ldots,p_{m_k})$ is not $\tau$-trapped; at each of these levels at least one of the tuples $\bar g[x_i\mapsto tp_j]$ is below its threshold, and so one fixed $j$ works at infinitely many levels. Thus $m_k$ pairwise distinct points of $tP$ are never all exceptions.

\section{Proof of Theorem~\ref{thm:all}}\label{sec:proof}

\begin{context}\label{ctx:quotients}
From now on, and until the end of Section~\ref{subsec:select}, $G$ is an infinite profinite metrizable group and $\mu=\mu_G$ is its Haar measure; accordingly, for $1\leq r<\omega$ we write $\mu^r$ for the product measure $\mu_G^r$ on $G^r$ (Notation~\ref{not:product}). We fix finite groups $K_n$ and continuous surjective homomorphisms $\pi_n:G\to K_n$, for $n<\omega$, such that $|K_n|\geq2^{n+1}$ (Lemma~\ref{lem:finite-quotients}). For a finite set $I$ of positive integers and a tuple $\bar g=(g_i)_{i\in I}\in G^I$ we write $\pi_n(\bar g)=(\pi_n(g_i))_{i\in I}\in K_n^I$.
\end{context}

\subsection{Proportions of solutions and thresholds}\label{subsec:equations}

\begin{definition}\label{def:F}
Let $\mathfrak{e}=\mathfrak{e}(k)$ be an equation, $n<\omega$, $I\subseteq[1,k]$, $s=|I|$ and $\bar a\in K_n^I$. The tuple $\bar a$ has $|K_n|^{k-s}$ completions in $K_n^k$ (Definition~\ref{def:equations}(\ref{eq:completion})), and we let $F^{\mathfrak{e}(k),s}_n(\bar a)$ be the proportion of the completions of $\bar a$ which are solutions of $\mathfrak{e}$ in $K_n$.
\end{definition}

\begin{lemma}\label{lem:F}
Let $\mathfrak{e}=\mathfrak{e}(k)$ be an equation, $n<\omega$, $I\subseteq[1,k]$, $s=|I|$ and $\bar a\in K_n^I$.
\begin{enumerate}
\item\label{F:empty} If $s=0$, so that $\bar a$ is the empty tuple $\varnothing$, then $F^{\mathfrak{e}(k),0}_n(\varnothing)=1/|K_n|$.
\item\label{F:average} If $i\in[1,k]\setminus I$, then $F^{\mathfrak{e}(k),s}_n(\bar a)$ is the average of the numbers $F^{\mathfrak{e}(k),s+1}_n(\bar a[x_i\mapsto c])$, for $c\in K_n$. That is,
$$|K_n|\,F^{\mathfrak{e}(k),s}_n(\bar a)=\sum_{c\in K_n}F^{\mathfrak{e}(k),s+1}_n(\bar a[x_i\mapsto c]).$$
\item\label{F:solution} If $s=k$, then $F^{\mathfrak{e}(k),k}_n(\bar a)=1$ if $\bar a$ is a solution of $\mathfrak{e}$ in $K_n$, and $F^{\mathfrak{e}(k),k}_n(\bar a)=0$ otherwise. Consequently, if $\bar g\in G^k$ is a solution of $\mathfrak{e}$ in $G$, then $F^{\mathfrak{e}(k),k}_n(\pi_n(\bar g))=1$.
\end{enumerate}
\end{lemma}

\begin{proof}
For $I'\subseteq[1,k]$ and $\bar a'\in K_n^{I'}$, let $\sigma(\bar a')$ be the number of the completions of $\bar a'$ which are solutions of $\mathfrak{e}$ in $K_n$; thus $F^{\mathfrak{e}(k),|I'|}_n(\bar a')=\sigma(\bar a')/|K_n|^{k-|I'|}$.

\smallskip\noindent
(1) In a solution $(b_1,\ldots,b_k)$ of $\mathfrak{e}$ in $K_n$ the first $k-1$ entries are arbitrary, and they determine the last one. Hence $\sigma(\varnothing)=|K_n|^{k-1}$, and $F^{\mathfrak{e}(k),0}_n(\varnothing)=|K_n|^{k-1}/|K_n|^k=1/|K_n|$.

\smallskip\noindent
(2) Every completion $\bar b$ of $\bar a$ is a completion of the tuple $\bar a[x_i\mapsto c]$ for exactly one $c\in K_n$, namely for $c=b_i$. Hence $\sigma(\bar a)=\sum_{c\in K_n}\sigma(\bar a[x_i\mapsto c])$, and dividing by $|K_n|^{k-1-s}$ we obtain the formula.

\smallskip\noindent
(3) If $s=k$, then the only completion of $\bar a$ is $\bar a$ itself. Moreover, since $\pi_n$ is a homomorphism, $\pi_n(\bar g)$ is a solution of $\mathfrak{e}$ in $K_n$ whenever $\bar g$ is a solution of $\mathfrak{e}$ in $G$.
\end{proof}

\begin{definition}\label{def:thresholds}
For every $1\leq k<\omega$, every $n<\omega$ and every $0\leq s\leq k$ we put
\[
\beta^{(k)}_{n,s}=|K_n|^{-(k+1-s)/(k+1)},\quad\varepsilon^{(k)}_n=|K_n|^{-1/(k+1)},\quad m_k=k(k+1)+1.
\]
Here $(k)$ is an upper index, which stands for the number of the unknowns of an equation $\mathfrak{e}=\mathfrak{e}(k)$, and not an exponent; we call $\beta^{(k)}_{n,s}$ the \emph{threshold} at level $n$ for the $s$-tuples of an equation with $k$ unknowns. For an equation $\mathfrak{e}=\mathfrak{e}(k)$, $n<\omega$ and $I\subseteq[1,k]$ with $|I|=s$, we say that a tuple $\bar a\in K_n^I$ is \emph{below its threshold} if $F^{\mathfrak{e}(k),s}_n(\bar a)\leq\beta^{(k)}_{n,s}$, and that it is \emph{above its threshold} otherwise.
\end{definition}

\begin{lemma}\label{lem:thresholds}
Let $1\leq k<\omega$.
\begin{enumerate}
\item\label{thr:empty} We have $\beta^{(k)}_{n,0}=1/|K_n|$ for every $n<\omega$.
\item\label{thr:full} We have $\beta^{(k)}_{n,k}<1$ for every $n<\omega$.
\item\label{thr:ratio} We have $\beta^{(k)}_{n,s}=\varepsilon^{(k)}_n\,\beta^{(k)}_{n,s+1}$ for every $n<\omega$ and every $0\leq s<k$.
\item\label{thr:sum} We have $\sum_{n<\omega}|K_n|^k\,(\varepsilon^{(k)}_n)^{m_k}<\infty$.
\end{enumerate}
\end{lemma}

\begin{proof}
Items (1)--(3) are immediate from the definitions, because $|K_n|\geq2$. For (4), notice that $m_k/(k+1)=k+\frac{1}{k+1}$; hence $|K_n|^k\,(\varepsilon^{(k)}_n)^{m_k}=|K_n|^{-1/(k+1)}\leq2^{-(n+1)/(k+1)}$, because $|K_n|\geq2^{n+1}$, and the geometric series $\sum_{n<\omega}2^{-(n+1)/(k+1)}$ converges.
\end{proof}

In the rest of the proof we use only the four properties of Lemma~\ref{lem:thresholds}, and neither the formulas of Definition~\ref{def:thresholds} nor the bound $|K_n|\geq2^{n+1}$. The formulas are found as follows. Write $q=|K_n|$. The thresholds go from $1/q$, the proportion of the solutions of an equation among all the tuples, to $1$ in $k+1$ equal multiplicative steps, and they stop one step early, because the last threshold has to be smaller than $1$. With $m$ points, the bound of the counting argument of Section~\ref{subsec:cantor} is $q^k\,(\varepsilon^{(k)}_n)^m$: for $m=k(k+1)$ it is exactly $1$, and one more point brings it down to $q^{-1/(k+1)}$, which is the general term of a convergent series.

\subsection{The counting argument}\label{subsec:finite}

\begin{notation}\label{not:tests}
A \emph{test} is a triple $\tau=(\mathfrak{e},I,i)$, where $\mathfrak{e}=\mathfrak{e}(k)$ is an equation, $I\subseteq[1,k]$ and $i\in[1,k]\setminus I$; thus $|I|<k$. Let $\tau=(\mathfrak{e},I,i)$ be a test, $s=|I|$ and $n<\omega$. The \emph{bad sets of $\tau$ at level $n$} are the subsets of $K_n$ of the form
\[
\Bad^\tau_n(\bar a,d)=\{q\in K_n:F^{\mathfrak{e}(k),s+1}_n(\bar a[x_i\mapsto dq])>\beta^{(k)}_{n,s+1}\},
\]
for $\bar a\in K_n^I$ such that $F^{\mathfrak{e}(k),s}_n(\bar a)\leq\beta^{(k)}_{n,s}$ and for $d\in K_n$; here $dq$ is the product of the elements $d$ and $q$ in the group $K_n$, and $\bar a[x_i\mapsto dq]$ is the tuple which extends $\bar a$ by giving the value $dq$ to the unknown $x_i$ (Definition~\ref{def:equations}(\ref{eq:extend})). In other words, $\Bad^\tau_n(\bar a,d)$ is the left translate by $d^{-1}$ of the set of the $c\in K_n$ such that $F^{\mathfrak{e}(k),s+1}_n(\bar a[x_i\mapsto c])>\beta^{(k)}_{n,s+1}$. As in Section~\ref{sec:outline}, we say that an $m_k$-tuple $\bar z=(z_1,\ldots,z_{m_k})\in G^{m_k}$ is \emph{$\tau$-trapped at level $n$} if there is a bad set $\Bad^\tau_n(\bar a,d)$ of $\tau$ at level $n$ such that $\pi_n(z_j)\in\Bad^\tau_n(\bar a,d)$ for every $j\in[1,m_k]$, and that it has \emph{property~\starprop} if it is $\tau$-trapped only at finitely many levels $n<\omega$. We let $E^\tau_n$ be the set of the $m_k$-tuples in $G^{m_k}$ which are
$\tau$-trapped at level $n$, that is, we have
\[
E^\tau_n=\bigcup\bigl(\pi_n^{-1}(\Bad^\tau_n(\bar a,d))\bigr)^{m_k},
\]
where $\Bad^\tau_n(\bar a,d)$ ranges over the bad sets of $\tau$ at level $n$. We let
\[
N^\tau=\bigcap_{n_0<\omega}\ \bigcup_{n\geq n_0}E^\tau_n
\]
be the set of the $m_k$-tuples in $G^{m_k}$ which are $\tau$-trapped at
infinitely many levels $n<\omega$, that is, which do not have
property~\starprop.
\end{notation}

\begin{lemma}\label{lem:bad-small}
Let $\tau=(\mathfrak{e},I,i)$ be a test, where $\mathfrak{e}=\mathfrak{e}(k)$, and let $n<\omega$. Then every bad set of $\tau$ at level $n$ has at most $\varepsilon^{(k)}_n\,|K_n|$ elements.
\end{lemma}

\begin{proof}
Let $s=|I|$. Consider a bad set $\Bad^\tau_n(\bar a,d)$, where $\bar a\in K_n^I$, $F^{\mathfrak{e}(k),s}_n(\bar a)\leq\beta^{(k)}_{n,s}$ and $d\in K_n$, and let $f(c)=F^{\mathfrak{e}(k),s+1}_n(\bar a[x_i\mapsto c])$ for $c\in K_n$. The values of $f$ are nonnegative, the map $q\mapsto dq$ is injective, and $f(dq)>\beta^{(k)}_{n,s+1}$ for every $q\in\Bad^\tau_n(\bar a,d)$. Hence, by Lemma~\ref{lem:F}(\ref{F:average}), we have
\[
|\Bad^\tau_n(\bar a,d)|\,\beta^{(k)}_{n,s+1}\leq\sum_{q\in\Bad^\tau_n(\bar a,d)}f(dq)\leq\sum_{c\in K_n}f(c)=|K_n|\,F^{\mathfrak{e}(k),s}_n(\bar a)\leq|K_n|\,\beta^{(k)}_{n,s}.
\]
Since $s<k$, we have $\beta^{(k)}_{n,s}=\varepsilon^{(k)}_n\,\beta^{(k)}_{n,s+1}$ by Lemma~\ref{lem:thresholds}(\ref{thr:ratio}), and so $|\Bad^\tau_n(\bar a,d)|\leq\varepsilon^{(k)}_n\,|K_n|$. This is Markov's inequality \cite[(5.31)]{Billingsley}, in the form which is needed here.
\end{proof}

\subsection{The Cantor set}\label{subsec:cantor}

Item~(\ref{null:limsup}) of the next lemma is an instance of the first Borel--Cantelli lemma of probability theory \cite[Theorem~4.3]{Billingsley}, whose short proof we repeat.

\begin{lemma}\label{lem:null}
Let $\tau=(\mathfrak{e},I,i)$ be a test, where $\mathfrak{e}=\mathfrak{e}(k)$. Let $E^\tau_n$, for $n<\omega$, and $N^\tau$ be the subsets of $G^{m_k}$ defined in Notation~\ref{not:tests}.
\begin{enumerate}
\item\label{null:level} For every $n<\omega$, the set $E^\tau_n$ is open and closed in $G^{m_k}$, and $\mu^{m_k}(E^\tau_n)\leq|K_n|^k\,(\varepsilon^{(k)}_n)^{m_k}$.
\item\label{null:limsup} The set $N^\tau$ is a Borel subset of $G^{m_k}$, and $\mu^{m_k}(N^\tau)=0$; that is, almost every $m_k$-tuple in $G^{m_k}$ has property~\starprop{} (see Notation~\ref{not:tests}).
\end{enumerate}
\end{lemma}

\begin{proof}
(1) Let $n<\omega$. For a bad set $\Bad^\tau_n(\bar a,d)$ of $\tau$ at level $n$, the set of the $m_k$-tuples $\bar z\in G^{m_k}$ such that $\pi_n(z_j)\in\Bad^\tau_n(\bar a,d)$ for every $j\in[1,m_k]$ is the product of $m_k$ copies of the set $\pi_n^{-1}(\Bad^\tau_n(\bar a,d))$. By Lemma~\ref{lem:haar-basic}(\ref{haar:finite}), the set $\pi_n^{-1}(\Bad^\tau_n(\bar a,d))$ is open and closed in $G$ and has measure $|\Bad^\tau_n(\bar a,d)|/|K_n|$, which is at most $\varepsilon^{(k)}_n$ by Lemma~\ref{lem:bad-small}. Hence the product is open and closed in $G^{m_k}$, and its measure is at most $(\varepsilon^{(k)}_n)^{m_k}$, by the defining property of the product measure $\mu^{m_k}$ (Notation~\ref{not:product}). The set $E^\tau_n$ is the union of these products, where $\Bad^\tau_n(\bar a,d)$ ranges over the bad sets of $\tau$ at level $n$. There are at most $|K_n|^k$ bad sets of $\tau$ at level $n$, because there are $|K_n|^{|I|+1}$ pairs $(\bar a,d)$ with $\bar a\in K_n^I$ and $d\in K_n$, and $|I|<k$. Therefore $E^\tau_n$ is open and closed in $G^{m_k}$, and $\mu^{m_k}(E^\tau_n)\leq|K_n|^k\,(\varepsilon^{(k)}_n)^{m_k}$.

\smallskip\noindent
(2) The set $N^\tau=\bigcap_{n_0<\omega}\ \bigcup_{n\geq n_0}E^\tau_n$ is a Borel set, because the sets $E^\tau_n$ are Borel sets by (1). For every $n_0<\omega$ we have $N^\tau\subseteq\bigcup_{n\geq n_0}E^\tau_n$, and so $\mu^{m_k}(N^\tau)\leq\sum_{n\geq n_0}\mu^{m_k}(E^\tau_n)\leq\sum_{n\geq n_0}|K_n|^k\,(\varepsilon^{(k)}_n)^{m_k}$ by (1). Since the series $\sum_{n<\omega}|K_n|^k\,(\varepsilon^{(k)}_n)^{m_k}$ converges (Lemma~\ref{lem:thresholds}(\ref{thr:sum})), the right-hand side tends to $0$ as $n_0\to\infty$. Hence $\mu^{m_k}(N^\tau)=0$.
\end{proof}

\begin{lemma}\label{lem:cantor}
There is a Cantor set $P\subseteq G$ with the following property. Let $\tau=(\mathfrak{e},I,i)$ be a test, where $\mathfrak{e}=\mathfrak{e}(k)$, and let $p_1,\ldots,p_{m_k}$ be pairwise distinct points of $P$. Then the $m_k$-tuple $(p_1,\ldots,p_{m_k})$ does not belong to the set $N^\tau$ of Notation~\ref{not:tests}, that is, it has property~\starprop.
\end{lemma}

\begin{proof}
There are countably many tests, because there are countably many equations (Notation~\ref{not:words} and Definition~\ref{def:equations}) and for every equation $\mathfrak{e}=\mathfrak{e}(k)$ there are finitely many pairs $(I,i)$ such that $(\mathfrak{e},I,i)$ is a test (Notation~\ref{not:tests}). For every test $\tau=(\mathfrak{e},I,i)$, where $\mathfrak{e}=\mathfrak{e}(k)$, the set $N^\tau$ is a Borel subset of $G^{m_k}$ and $\mu^{m_k}(N^\tau)=0$, by Lemma~\ref{lem:null}(\ref{null:limsup}). Hence, by Lemma~\ref{lem:mycielski}, applied to the sets $N^\tau$, there is a Cantor set $P\subseteq G$ such that $(p_1,\ldots,p_{m_k})\notin N^\tau$ for every test $\tau=(\mathfrak{e},I,i)$, where $\mathfrak{e}=\mathfrak{e}(k)$, and all pairwise distinct $p_1,\ldots,p_{m_k}\in P$.
\end{proof}

\begin{context}\label{ctx:cantor}
From now on, and until the end of Section~\ref{subsec:select}, we fix a Cantor set $P\subseteq G$ as in Lemma~\ref{lem:cantor}.
\end{context}

\subsection{Admissibility}\label{subsec:admissible}

\begin{definition}\label{def:admissible}
Let $\mathfrak{e}=\mathfrak{e}(k)$ be an equation, $I\subseteq[1,k]$, $s=|I|$ and $\bar g\in G^I$. We put
\[
L^{\mathfrak{e}}(\bar g)=\bigl\{n<\omega:F^{\mathfrak{e}(k),s}_{n}(\pi_{n}(\bar g))\leq\beta^{(k)}_{n,s}\bigr\},
\]
where $\pi_n(\bar g)=(\pi_n(g_i))_{i\in I}\in K_n^I$ (Context~\ref{ctx:quotients}), and we say that the tuple $\bar g$ is \emph{admissible for the equation $\mathfrak{e}$} if the set $L^{\mathfrak{e}}(\bar g)$ is infinite. Thus, in the terminology of Section~\ref{sec:outline}, $L^{\mathfrak{e}}(\bar g)$ is the set of the levels at which the tuple $\bar g$ is below its threshold, and $\bar g$ is admissible for $\mathfrak{e}$ if it is below its threshold at infinitely many levels.
\end{definition}

\begin{lemma}\label{lem:adm-easy}
Let $\mathfrak{e}\doteq w(x_1,\ldots,x_{k-1})=x_k$ be an equation.
\begin{enumerate}
\item\label{adm:empty} The empty tuple $\varnothing\in G^{\varnothing}$ is admissible for $\mathfrak{e}$.
\item\label{adm:full} If a tuple $\bar g\in G^k$ is admissible for $\mathfrak{e}$, then $\bar g$ is not a solution of $\mathfrak{e}$ in $G$, that is, $w(g_1,\ldots,g_{k-1})\ne g_k$.
\end{enumerate}
\end{lemma}

\begin{proof}
(1) For every $n<\omega$ the tuple $\pi_n(\varnothing)$ is the empty tuple, and $F^{\mathfrak{e}(k),0}_n(\varnothing)=1/|K_n|\leq\beta^{(k)}_{n,0}$ by Lemma~\ref{lem:F}(\ref{F:empty}) and Lemma~\ref{lem:thresholds}(\ref{thr:empty}). Hence $L^{\mathfrak{e}}(\varnothing)=\omega$, which is an infinite set.

\smallskip\noindent
(2) Suppose that $\bar g\in G^k$ is a solution of $\mathfrak{e}$ in $G$. By Lemma~\ref{lem:F}(\ref{F:solution}) we have $F^{\mathfrak{e}(k),k}_n(\pi_n(\bar g))=1$ for every $n<\omega$, whereas $\beta^{(k)}_{n,k}<1$ (Lemma~\ref{lem:thresholds}(\ref{thr:full})). Hence $L^{\mathfrak{e}}(\bar g)=\varnothing$, and the tuple $\bar g$ is not admissible for $\mathfrak{e}$.
\end{proof}

The following lemma is the heart of the proof of Theorem~\ref{thm:all}: a tuple which is admissible for an equation remains admissible when one more unknown receives as its value a point of a translate $tP$ of $P$, with fewer than $m_k$ exceptions.

\begin{lemma}\label{lem:extension}
Let $\tau=(\mathfrak{e},I,i)$ be a test, where $\mathfrak{e}=\mathfrak{e}(k)$. Let $t\in G$ and let $\bar g\in G^I$ be a tuple which is admissible for $\mathfrak{e}$. Then there are fewer than $m_k$ points $u$ of the translate $tP=\{tp:p\in P\}$ such that the tuple $\bar g[x_i\mapsto u]$ is not admissible for $\mathfrak{e}$.
\end{lemma}

\begin{proof}
Put $s=|I|$, and let $u_1,\ldots,u_{m_k}$ be pairwise distinct points of $tP$. We show that the tuple $\bar g[x_i\mapsto u_j]$ is admissible for $\mathfrak{e}$ for at least one $j\in[1,m_k]$; this proves the lemma. Write $u_j=tp_j$ with $p_j\in P$; the points $p_1,\ldots,p_{m_k}$ are pairwise distinct. For $j\in[1,m_k]$ put $L_j=L^{\mathfrak{e}}(\bar g[x_i\mapsto u_j])$ (Definition~\ref{def:admissible}); since $\bar g[x_i\mapsto u_j]$ is an $(s+1)$-tuple, this is the set of the $n<\omega$ such that $F^{\mathfrak{e}(k),s+1}_n(\pi_n(\bar g[x_i\mapsto u_j]))\leq\beta^{(k)}_{n,s+1}$.

\smallskip\noindent
Let $L$ be the set of the $n\in L^{\mathfrak{e}}(\bar g)$ such that the $m_k$-tuple $(p_1,\ldots,p_{m_k})$ is not $\tau$-trapped at level $n$ (Notation~\ref{not:tests}). The set $L^{\mathfrak{e}}(\bar g)$ is infinite, because $\bar g$ is admissible for $\mathfrak{e}$, and by Lemma~\ref{lem:cantor} the $m_k$-tuple $(p_1,\ldots,p_{m_k})$ has property~\starprop, that is, it is $\tau$-trapped only at finitely many levels. Hence the set $L$ is infinite.

\smallskip\noindent
We show that $L\subseteq L_1\cup\cdots\cup L_{m_k}$. Let $n\in L$, and put $\bar a=\pi_n(\bar g)$ and $d=\pi_n(t)$. Since $n\in L^{\mathfrak{e}}(\bar g)$, we have $F^{\mathfrak{e}(k),s}_n(\bar a)\leq\beta^{(k)}_{n,s}$, so that the bad set $\Bad^\tau_n(\bar a,d)$ of $\tau$ at level $n$ is defined (Notation~\ref{not:tests}). Since the $m_k$-tuple $(p_1,\ldots,p_{m_k})$ is not $\tau$-trapped at level $n$, this bad set does not contain all the elements $\pi_n(p_1),\ldots,\pi_n(p_{m_k})$; so there is $j\in[1,m_k]$ such that $\pi_n(p_j)\notin\Bad^\tau_n(\bar a,d)$, that is, $F^{\mathfrak{e}(k),s+1}_n(\bar a[x_i\mapsto d\,\pi_n(p_j)])\leq\beta^{(k)}_{n,s+1}$. Since $\pi_n$ is a homomorphism, we have $\pi_n(u_j)=\pi_n(t)\pi_n(p_j)=d\,\pi_n(p_j)$, and hence $\pi_n(\bar g[x_i\mapsto u_j])=\bar a[x_i\mapsto d\,\pi_n(p_j)]$. Thus $n\in L_j$.

\smallskip\noindent
Finally, since the infinite set $L$ is contained in the union of the finitely many sets $L_1,\ldots,L_{m_k}$, at least one of these sets is infinite; that is, the tuple $\bar g[x_i\mapsto u_j]$ is admissible for $\mathfrak{e}$ for some $j\in[1,m_k]$.
\end{proof}

\subsection{The choice of the points}\label{subsec:select}

\begin{proposition}\label{prop:select}
Let $G$ be an infinite profinite metrizable group and $(C_\alpha)_{\alpha<\cc}$ a sequence of subsets of $G$, each of which is a compact set of positive Haar measure or a dense $G_\delta$ set. Then there are pairwise distinct points $c^*_\alpha\in C_\alpha$, for $\alpha<\cc$, such that the set $\{c^*_\alpha:\alpha<\cc\}$ is irredundant.
\end{proposition}

\begin{proof}
We use the Cantor set $P$ of Context~\ref{ctx:cantor}. Consider the following condition on a set $A\subseteq G$.
\begin{equation*}\tag*{$(*)$}
\parbox{.84\textwidth}{For every equation $\mathfrak{e}=\mathfrak{e}(k)$ and every $I\subseteq[1,k]$, every tuple $\bar g\in G^I$ whose coordinates are pairwise distinct elements of $A$ is admissible for~$\mathfrak{e}$.}
\end{equation*}
By recursion on $\alpha<\cc$ we choose points $c^*_\alpha\in C_\alpha$ in such a way that $c^*_\alpha\ne c^*_\beta$ for every $\beta<\alpha$ and that, for every $\alpha\leq\cc$, the set $B_\alpha=\{c^*_\beta:\beta<\alpha\}$ of the points chosen before stage $\alpha$ satisfies $(*)$. The set $B_0=\varnothing$ satisfies $(*)$, because the only tuple to be considered is the empty tuple, which is admissible for every equation by Lemma~\ref{lem:adm-easy}(\ref{adm:empty}). If $\alpha\leq\cc$ is a limit ordinal and $B_\beta$ satisfies $(*)$ for every $\beta<\alpha$, then $B_\alpha$ satisfies $(*)$, because the finitely many coordinates of a tuple of elements of $B_\alpha$ all belong to $B_\beta$ for some $\beta<\alpha$. Thus all we have to do is the successor step: given $\alpha<\cc$ such that $B_\alpha$ satisfies $(*)$, we find a point $c^*_\alpha\in C_\alpha\setminus B_\alpha$ such that $B_{\alpha+1}=B_\alpha\cup\{c^*_\alpha\}$ satisfies $(*)$.

\smallskip\noindent
By Lemma~\ref{lem:translates} there is $t\in G$ such that $|C_\alpha\cap tP|=\cc$. Let $\tau=(\mathfrak{e},I,i)$ be a test and $\bar g\in G^I$ a tuple whose coordinates are pairwise distinct elements of $B_\alpha$. Then $\bar g$ is admissible for $\mathfrak{e}$ by $(*)$, and so, by Lemma~\ref{lem:extension}, only finitely many points $u$ of $tP$ are such that the tuple $\bar g[x_i\mapsto u]$ is not admissible for $\mathfrak{e}$; we say that these points are \emph{excluded} by $\tau$ and $\bar g$. Put $\kappa=\max\{|\alpha|,\aleph_0\}$, so that $\kappa<\cc$. There are countably many tests, and for each of them there are at most $\kappa$ tuples $\bar g$ as above, each of which excludes only finitely many points; hence at most $\aleph_0\cdot\kappa=\kappa$ points of $tP$ are excluded by some test and some tuple. Since $|C_\alpha\cap tP|=\cc$ and $|B_\alpha|\leq\kappa$, we can choose a point $c^*_\alpha\in C_\alpha\cap tP$ which does not belong to $B_\alpha$ and which is not excluded by any test and any tuple.

\smallskip\noindent
We verify that $B_{\alpha+1}$ satisfies $(*)$. Let $\mathfrak{e}=\mathfrak{e}(k)$ be an equation, $I\subseteq[1,k]$, and $\bar g\in G^I$ a tuple whose coordinates are pairwise distinct elements of $B_{\alpha+1}$. If $c^*_\alpha$ is not a coordinate of $\bar g$, then $\bar g$ is admissible for $\mathfrak{e}$, because $B_\alpha$ satisfies $(*)$. Otherwise $g_i=c^*_\alpha$ for exactly one $i\in I$, and $\bar g=\bar g'[x_i\mapsto c^*_\alpha]$, where $\bar g'=(g_j)_{j\in I\setminus\{i\}}$ is a tuple whose coordinates are pairwise distinct elements of $B_\alpha$. Since $c^*_\alpha$ is not excluded by the test $(\mathfrak{e},I\setminus\{i\},i)$ and the tuple $\bar g'$, the tuple $\bar g$ is admissible for $\mathfrak{e}$.

\smallskip\noindent
This completes the recursion, and the set $B_{\cc}=\{c^*_\alpha:\alpha<\cc\}$ satisfies $(*)$. It follows that $B_{\cc}$ is irredundant. Indeed, let $1\leq k<\omega$, let $w(x_1,\ldots,x_{k-1})$ be a word, and let $a_1,\ldots,a_k$ be pairwise distinct elements of $B_{\cc}$. By $(*)$, with $I=[1,k]$, the tuple $(a_1,\ldots,a_k)$ is admissible for the equation $w(x_1,\ldots,x_{k-1})=x_k$, and so $w(a_1,\ldots,a_{k-1})\ne a_k$ by Lemma~\ref{lem:adm-easy}(\ref{adm:full}). Hence $B_{\cc}$ is irredundant by Lemma~\ref{lem:irredundant-words}.
\end{proof}

\subsection{Proof of Theorem~\ref{thm:all}}\label{subsec:conclusion}

\begin{restate}{Theorem}{thm:all}
\MainHaarStatement
\end{restate}

\begin{proof}
Let $\mathcal C$ be the set of the subsets of $G$ which are compact sets of positive Haar measure or dense $G_\delta$ sets. Then $G\in\mathcal C$, and $|\mathcal C|\leq\cc$ by Lemma~\ref{lem:metrizable}. In order to apply Lemma~\ref{lem:split}, we need an irredundant subset of $G$ which is the union of three pairwise disjoint sets $A_0$, $A_1$ and $A_2$ of cardinality $\cc$, where $A_0$ meets every member of $\mathcal C$; nothing else is required of $A_1$ and $A_2$. We obtain it from Proposition~\ref{prop:select}. Divide $\cc$ into three pairwise disjoint sets $I_0$, $I_1$ and $I_2$ of cardinality $\cc$. Since $|\mathcal C|\leq\cc$, there is a sequence $(C_\alpha)_{\alpha<\cc}$ of members of $\mathcal C$ such that every member of $\mathcal C$ is $C_\alpha$ for some $\alpha\in I_0$, and $C_\alpha=G$ for every $\alpha\in I_1\cup I_2$. By Proposition~\ref{prop:select} there are pairwise distinct points $c^*_\alpha\in C_\alpha$, for $\alpha<\cc$, which form an irredundant set, and we let $A_j=\{c^*_\alpha:\alpha\in I_j\}$ for $j\in\{0,1,2\}$.

\smallskip\noindent
For $Y\subseteq A_2$ let $H_Y=\langle A_0\cup Y\rangle$. By Lemma~\ref{lem:split}, these are $2^{\cc}$ distinct subgroups of $G$, and each of them has index $\cc$ in $G$, has Haar outer measure one, is dense in $G$ and is nonmeager; hence none of them has the Baire property, by Lemma~\ref{lem:no-BP}. Since $G$ has only $2^{\cc}$ subsets (Lemma~\ref{lem:metrizable}), it has exactly $2^{\cc}$ subgroups with the three properties of the statement. Finally, every subgroup of $G$ of index $\cc$ and of Haar outer measure one is different from $G$, and so it is dense in $G$, has Haar inner measure zero and is not Haar measurable, by Lemma~\ref{lem:proper}.
\end{proof}

\end{document}